\documentclass[hidelinks,onefignum,onetabnum]{siamart_251216/siamart251216}

\usepackage[utf8]{inputenc}

\title{Parallel-in-Time relaxation for chaotic systems with timescale-independent convergence}
\author{
    David A. Vargas\thanks{Sandia National Laboratories, Albuquerque, New Mexico, USA (\email{davarga@sandia.gov}).}
    \and Patrick Blonigan\footnotemark[1]
    \and Eric C. Cyr\footnotemark[1]
    \and Robert D. Falgout\thanks{Lawrence Livermore National Laboratory, Livermore, California, USA}
    \and Stefanie G\"{u}nther\footnotemark[2]
    \and Jacob B. Schroder\thanks{Department of Mathematics and Statistics, University of New Mexico, Albuquerque, USA }
    }

\usepackage{mathtools}
\usepackage{amsfonts}
\usepackage{amsopn}
\usepackage{amssymb}
\usepackage{algorithm}
\usepackage{algpseudocode}
\usepackage{xcolor}
\usepackage[english]{babel}
\usepackage[autostyle, english = american]{csquotes}
\MakeOuterQuote{"}

\usepackage{hyperref}

\usepackage{graphicx}
\usepackage{subcaption}

\newlength{\lineGold}
\newlength{\textGold}
\newsiamremark{remark}{Remark}

\renewcommand{\epsilon}{\varepsilon}
\renewcommand{\vec}[1]{\boldsymbol #1}
\newcommand{\R}{\mathbb{R}}
\newcommand{\vv}{\vec{v}}

\newcommand{\vu}{\vec{u}}
\newcommand{\ve}{\vec{e}}
\newcommand{\vr}{\vec{r}}
\newcommand{\vf}{\vec{f}}

\newcommand{\vp}{\vec{p}}

\newcommand{\deriv}[2]{\frac{\mathrm{d} #1}{\mathrm{d} #2}}
\newcommand{\pderiv}[2]{\frac{\partial #1}{\partial #2}}
\DeclareMathOperator{\diag}{diag}
\DeclareMathOperator*{\argmin}{arg\,min}
\DeclareMathOperator{\sech}{sech}
\DeclareMathOperator{\ind}{ind}
\newcommand{\BigO}[1]{\ensuremath{\mathcal{O}{\left(#1\right)}}}
\newcommand{\range}{\mathrm{range}\,}
\newcommand{\rank}{\mathrm{rank}\,}

\newcommand{\vaug}{\hat{\vv}}
\newcommand{\Vaug}{\hat{V}}
\newcommand{\uaug}{\hat{\vu}}
\newcommand{\ORB}{\Omega}
\newcommand{\RED}{\Omega_{R}}
\newcommand{\BLK}{\Omega_{B}}

\newcommand{\LS}{\mathrm{LS}}
\newcommand{\LSR}{\mathrm{LSR}}

\begin{document}

\maketitle

\begin{abstract}
    Parallel in Time (PinT) methods promise to enable simulations at extreme scale for systems where spatial parallelism has become saturated and sequential time stepping is a bottleneck.
    However, established PinT algorithms fail when applied to systems with chaotic dynamics.
    We identify a mechanism for the breakdown of a simple parallel domain-decomposition in time under chaotic dynamics, and propose Local Shadowing Relaxation (LSR), a new PinT relaxation based on shadowing that circumvents this breakdown.
    Rather than propagating a fixed initial condition forward in time in each local time interval, LSR finds a nearby solution, or \emph{shadow}, that satisfies the physics of the problem while not diverging too far from the current solution guess.
    Thus replacing local initial value problems with local shadowing problems.
    We provide analytical evidence that LSR converges, with local linear convergence to the least squares shadow at a rate independent of the length of the simulation.
    We then demonstrate numerically that a solver based on multigrid in time using LSR as a smoother can produce high fidelity trajectories of the three-dimensional Lorenz system with nearly optimal PinT scaling from an inaccurate or even completely random initial guess.
\end{abstract}



\section{Introduction}%
\label{sec:Intro}

Typically, time-dependent physical systems, such as ordinary differential equations (ODEs), are simulated using time stepping.
This means that given an initial state $\vu(t_0)$ at time $t_0$, the state at a later time is approximated using
\begin{equation}
    \vu(t_0 + h) \approx \Phi(\vu(t_0), h),
\end{equation}
where $\Phi : \R^{n_s + 1} \to \R^{n_s}$ is a nonlinear time-stepping operator approximating the flow map of the system.
Letting $t_i = t_0 + ih$ and $\vu_i = \vu(t_i)$, to find the state of the system at a much later time $\vu_{n_t}$, many sequential applications of $\Phi$ are typically used, i.e.
\begin{equation}
    \label{eqn:timestepping}
    \vu_i = \Phi(\vu_{i-1}, h), \text{ for } i \in 1:n_t.
\end{equation}
This is called sequential time stepping.
Throughout this paper the single argument $\Phi(\vu_i) = \Phi(\vu_i, h)$ may also be used when $h$ is assumed to be constant in time. 

In simulations at extreme scale, the system is typically parallelized in space, so that each application of the operator $\Phi$ can be accelerated according to available resources.
However, spatial parallelism can become saturated before all available resources are utilized, and simply scaling up the problem is not a perfect solution, since increasing spatial resolution typically requires a similar refinement in temporal resolution, leading to a bottleneck in the time dimension.

Parallel in Time (PinT) methods attempt to overcome the sequential bottleneck of time stepping in extreme scale simulation by introducing concurrency to the time dimension.
Of the many PinT algorithms, which date back to 1964~\cite{Nievergelt64,ben_jacob_review,gander_review}, Multigrid-in-Time (MGinT) methods are especially promising because they have been demonstrated to scale optimally for parabolic systems.
This means that a parabolic system discretized over $n_t$ points in time and $n_s$ points in space can be solved in \BigO{n_s\log(n_t)} wall-clock time as long as the number of processors is scaled linearly with the number of time points.
Using space-time multigrid (STMG), the same simulation can be run in \BigO{\log(n)} time, with $n = n_s n_t$, given sufficient resources.
At high enough $n$, this is effectively constant time complexity when compared to sequential time stepping, which is at best \BigO{n_t}.
This remarkable result is due to the efficiency of parallel multigrid, which classically solves a problem in \BigO{1} iterations, each requiring $\BigO{n} + \BigO{\log(n)}$ work overall.
Then, since the basic building block of multigrid is relaxation, which can often be designed to be highly parallel, the overall problem can be solved with logarithmic complexity given \BigO{n} processors.

Parabolic systems, such as the heat equation, are ideal for PinT because the dynamics are dominated by exponential decay of transient modes, and thus the dependence of future states on prior states is relaxed over longer time scales.
In contrast, chaotic systems are pathologically sensitive to small errors, and this sensitivity causes standard PinT algorithms to fail over long time scales \cite{Vargas2023Chaos}.
Despite some recent success improving convergence of the Multigrid Reduction in Time (MGRIT) algorithm for chaotic systems \cite{Vargas2023Chaos}, the fundamental problem of applying MGinT to chaotic systems has thus far not been addressed:
the quality of the coarse-grid correction at later times depends exponentially on the residual at earlier times, and thus convergence depends at least linearly on the length of the physical time domain.
This is because, after several iterations of MGinT, the exponentially growing mode dominates, such that the residual norm is approximately an exponential function in time \cite{Vargas2023Chaos}, $\|\vr_t\| \approx e^{\lambda_0 t}\|\vr_0\|$, with average rate given by $\lambda_0$, the largest positive Lyapunov exponent of the system.
Therefore, assuming linear convergence with rate $\rho$ and infinite precision, it takes  
\begin{equation*}
    \BigO{-\log_{1/\rho}(\varepsilon e^{\lambda_0 t})} = \BigO{\frac{\log(\varepsilon) + \lambda_0 t}{\log(\rho)}}
\end{equation*}
iterations to converge to a fixed, uniform-in-time residual tolerance of $\varepsilon$.
Practically, for finite precision, once the residual near the beginning of time reaches machine precision the convergence will stall \cite{Vargas2023Chaos}.

In this work, we present Local Shadowing Relaxation (LSR), a novel PinT relaxation scheme for chaotic systems. LSR relaxes the dependence of future states on prior states using shadowing, eliminating the sensitivity of the coarse grid correction to the residual. Evidence suggests that this approach may be robust on arbitrarily long time domains for ergodic systems.
Rather than exactly propagating an initial condition forward through time, as in time stepping, shadowing poses an inverse problem that seeks a nearby trajectory, or \emph{shadow}, with a slightly different initial condition. This nearby trajectory remains close to a given reference trajectory, thus relaxing the dependence on a specific initial condition. 

First, we provide a brief introduction to PinT relaxation and MGinT, followed by a short review of shadowing for chaotic dynamical systems. 
We then present the LSR algorithm along with an analysis of its stability and convergence properties, from which we conclude that LSR should exhibit timescale independent convergence.
Finally, we provide numerical evidence supporting this analysis and demonstrating the potential utility of LSR by solving the chaotic Lorenz system with MGinT built on LSR.  
From these numerical results, we observe that this LSR-MGinT algorithm exhibits slow or no growth in iteration count as the length of the simulation grows, demonstrating for the first time near-optimal PinT scaling for a chaotic system.

\section{Parallel in Time (PinT)}%
\label{sec:PinT}

\subsection{PinT Relaxation}%
\label{sec:PinT_Relaxation}

\begin{figure}[h!]
\begin{minipage}{0.49\textwidth}
    \center
    \includegraphics[width=0.9\textwidth]{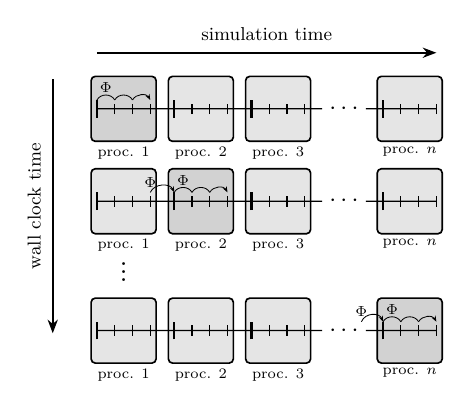}
    \caption{Sequential time stepping}
    \label{fig:timestepping}
\end{minipage}
\begin{minipage}{0.49\textwidth}
    \center
    \includegraphics[width=0.9\textwidth]{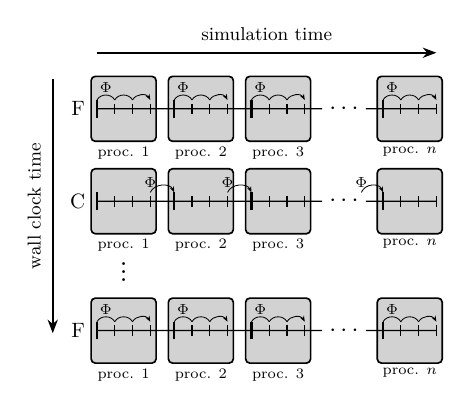}
    \caption{Time-parallel FCF relaxation}
    \label{fig:fcf}
\end{minipage}
\end{figure}

Divide the time domain from equation~\eqref{eqn:timestepping} and distribute it across a number of processors, where each processor stores a small number of consecutive time points.
Borrowing the language from the multigrid literature~\cite{ries1983mgrnote,MGRIT14}, the initial point owned by each processor is labeled as a C point, and each other point is an F point. 
Two adjacent C points and the F points between them are called a C interval.
As shown in Figure~\ref{fig:timestepping}, one could solve an initial value problem (IVP) on this domain by first solving the sub-problem on processor 1, which owns the initial condition $\vu_0$, then solving on processor 2 using the terminal point from processor 1 as the initial condition, and so on until all processors have the correct solution.
However, this simply implements sequential time stepping, albeit distributed across multiple processors, yielding no computational acceleration.
Instead, as shown in Figure~\ref{fig:fcf}, one can choose an initial guess for each processor, then solve the local IVP on all processors simultaneously.
This is known as F relaxation, because it updates the state at all F points concurrently.
Following F relaxation, each processor may compute an improved initial condition for the adjacent time interval, and then send this solution to the processor that owns that time point.
This is known as C relaxation.
FCF relaxation, illustrated in Figure~\ref{fig:fcf}, consists of alternating F and C relaxation.

FCF relaxation is arguably the most fundamental and easily understood PinT algorithm.
It is the relaxation method of choice for the popular MGRIT algorithm \cite{MGRIT14}, where it compares to parallel block Jacobi relaxation in classical multigrid.
Also, as pointed out in \cite{Vargas2023Chaos} and further explored in \cite{gander2024pararealalgorithmcoarsepropagator}, it can be shown that the well-studied Parareal algorithm \cite{maday2002parareal} is equivalent to FCF in the absence of a coarse propagator.
In this context, FCF is interpreted as domain decomposition (Schwarz) in time.

Notably, the exact time-stepping solution will be obtained on the first $k$ processors after $k$ iterations of FCF relaxation, and therefore the relaxation is guaranteed to obtain the correct solution in \BigO{n_t} iterations.
More interesting is the possibility for FCF to converge earlier to some finite tolerance in a constant number of iterations, independent of $n_t$.
This happens when $\Phi$ is a contraction mapping, (as observed for discretizations of the heat equation with Dirichlet boundary conditions) in which case the convergence rate of FCF relaxation is bounded by the Lipschitz constant of $\Phi$. 

\begin{theorem}\label{thm:fcf_conv}
Let $\Phi$ be Lipschitz continuous with constant $L$, then FCF relaxation with $\Phi$ on C-intervals of length $m$ converges linearly with rate no greater than $L^m$.
\end{theorem}
\begin{proof}
    Let $\ve_i^k = \vu_i^k - \vu^*_i$ be the error in the $k$th FCF iteration at time point $i$ relative to the exact solution $\vu^*$.
    Since $\Phi$ is $L$-Lipschitz, $\|\Phi(x) - \Phi(y)\| \leq L\|x - y\| \implies \|\ve_i^k\| = \|\Phi^m(\vu_{i-m}^{k-1}) - \Phi^m(\vu^*_{i-m})\| \leq L^m\|\ve_i^{k-1}\|$.
\end{proof}

When $L < 1$, $\Phi$ is a contraction mapping, and FCF is convergent.
Chaotic systems, however, evolve on a strange attractor.
Two trajectories near a strange attractor with nearby initial conditions will almost surely diverge from each other exponentially fast.
Clearly, the flow map $\Phi$ is not strictly contractive for chaotic systems, thus FCF is not convergent.

Several attempts have been made over the last decade to apply PinT to chaotic problems.
Early work on the Lorenz system and chaotic Kuramoto-Sivashinsky equation (KSE) demonstrated degraded convergence of two PinT algorithms when applied to chaotic systems~\cite{Gander2008LorenzParareal, PFASST}.
The works \cite{ReynoldsBarredo2012PlasmaTurbAnalParareal, Thibaut2018PararealTurbulence, Guzik2023MGRITTurbulence} all apply the Parareal algorithm to plasma or fluid turbulence, but use alternative energetic or statistical measures of convergence and do not fully resolve the fine space-time scales involved in the turbulence, effectively behaving more like a turbulence closure model than a direct solver.

In this work, we instead aim to produce a single, long, continuous trajectory which fully resolves the chaotic dynamics on the finest space-time scales for the first time with a PinT algorithm.

\subsection{Multigrid in Time (MGinT)}%
\label{sec:PinT_MGinT}

Multigrid algorithms utilize a hierarchy of computational grids where the set of coarse grids are used to iteratively correct the solution guess on the finest grid.
Generally, multigrid methods are defined in terms of three operations: relaxation (smoothing), restriction (coarsening), and prolongation (refinement).
With these operations defined, the two-level V-cycle algorithm can be implemented. 
Through recursive application of the two-level method any of the commonly used multilevel cycling strategies, such as V, F, or W-cycles, as well as full multigrid (FMG) may be implemented \cite{tutorial}.
Relaxation is typically a cheap, parallel iterative method that resolves some error modes quickly.
Unresolved "smooth" error modes may take exponentially more iterations or may never vanish under relaxation.
Meanwhile, the restriction and prolongation act as grid transfer operators, allowing the algorithm to coarsen the fine grid residual and apply coarse-grid corrections to the fine grid, respectively.

Since relaxation resolves some error modes quickly while leaving behind smooth modes, it is approximately a projection of the problem onto a lower dimensional subspace \cite{tutorial}.
If this subspace corresponds well with the range of the prolongation operator, the coarse grid will be able to accurately correct the smooth error modes left behind by relaxation.
Then the task of multigrid algorithm development is to find a coarse grid and smoother which are "complementary" in this way.

MGinT methods, like MGRIT, often rely on geometric coarsening to define the coarse-grid hierarchy, e.g. coarsening by rediscretizing the problem on a time grid having half as many points, thus doubling the time step size.
A complementary smoother for MGinT must therefore quickly resolve the fine-timescale features which become sub-grid scale on coarse grids.
In Section~\ref{sec:Contr_Smoothing}, we will see that LSR is naturally a complementary smoother to the geometric coarse grid, motivating the use of LSR as relaxation in MGinT in Section~\ref{sec:Results_MGinT}.

The authors' previous work applying MGRIT to chaotic systems relied on applying corrections to the coarse-grid dynamics, an approach with robust convergence only on timescales smaller than roughly 8 Lyapunov time ($T_\lambda = \log(10)/\lambda_0$ where $\lambda_0$ is the greatest positive Lyapunov exponent of the system) when using double precision arithmetic. 
For longer simulations, the algorithm failed to converge~\cite{Vargas2023Chaos}. 
For many "weakly" chaotic systems, i.e. systems for which $T_\lambda$ is long relative to all other physical time-scales of interest, $8T_\lambda$ is potentially long enough to enable a PinT speedup. 
Many systems of importance to climate and weather simulation as well as viscous fluid dynamics problems can be classified among such weakly chaotic systems \cite{krishnamurthy2019predictability}. 

In contrast, many systems, such as turbulent systems, have fast chaotic timescales so that $T_\lambda$ will likely be faster than most or all other relevant physical timescales. 
Optimal-scaling PinT for these such systems demands an algorithm with timescale independent convergence, that is, robust convergence on arbitrarily long time domains.
This is a difficult problem due to the exponential dependence of the solution at later times on the solution at earlier times, but this is only true as long as the problem is posed as an initial value problem (IVP). 
We show in Section~\ref{sec:Chaos} how a reformulation of the problem using shadowing eliminates the ill-conditioning by relaxing the initial condition.

\section{Chaos and Shadows}%
\label{sec:Chaos}

Many chaotic systems are structurally stable in the sense that, although a small perturbation to the system results in large \emph{forward} error, the \emph{backward} error is small.
This is formalized by the \emph{shadowing lemma}, Lemma~\ref{lem:shadowing}, for which we need to establish a few definitions.

First, $\vu^\epsilon$ is called an \emph{$\epsilon$-pseudo-orbit} of the flow map $\Phi(\vu, h)$ if 
\[ 
    \| \Phi(\vu^\epsilon_{i-1}, h) - \vu^\epsilon_{i} \| < \epsilon \;\; \forall i = 1, 2, \dots, n_t,
\] 
where we make explicit that the second argument of $\Phi$ is the time-step increment, $h$.
Next, we say that the orbit $\vu^s$ \emph{$\delta$-shadows} $\vu^\epsilon$ if there is a sequence of real numbers $\{\eta_i\}$ such that for all $i = 1,$ $2,$ $\dots,$ $n_t$, $\| \vu^s_i - \vu^\epsilon_i \| < \delta$, $\vu^s_i = \Phi(\vu^s_{i-1}, (1 + \eta_i)h)$, and $\left| \eta_i \right| < \delta $.
Note that by this definition, $\vu^s$ is an exact orbit of $\Phi$ on a time grid which has been perturbed by \emph{time dilation} factors $\eta_i$.
We are now ready to write the shadowing lemma.
\begin{lemma}[Shadowing Lemma]\label{lem:shadowing}
    Let $\Lambda$ be a hyperbolic invariant set of $\Phi$, then there exists a neighborhood $U$ of $\Lambda$ and positive real numbers $\epsilon_0$ and $L$ such that every $\epsilon$-pseudo-orbit $\vu^\epsilon \subset U$ with $\epsilon \leq \epsilon_0$ is $\delta$-shadowed by some $\vu^s$ where $\delta = L\epsilon$.
\end{lemma}
\begin{remark}
    See Theorem~1.5.1 in \cite{Pilyugin1999} for a more complete analytical exposition and proof.
    Since every approximate numerical trajectory is an $\epsilon$-pseudo-orbit of the true system, it will therefore have a $\delta$-close shadow which is an exact orbit of the system as long as $\epsilon$ is small and the trajectory is close enough to the strange attractor.
    The magnitude of $\delta = L\epsilon$ then is a backward error measure.
\end{remark}

The hyperbolic invariant set $\Lambda$ is key to making the shadowing lemma work.
In \cite{Pilyugin1999}, the author defines $\Lambda$ as a hyperbolic invariant of $\Phi$ if $\Lambda$ is compact and if the tangent space at every point $\vp \in \Lambda$ can be split into subspaces
\[
    E^u(\vp) \oplus E^s(\vp) \oplus E^n(\vp)
\]
where $E^u$, $E^s$, and $E^n$ are unstable, stable, and neutrally stable subspaces which are $\partial_{\vp} \Phi$-invariant so that
\[
    [\partial_{\vp}\Phi(\vp, h)] E^{u | n | s}(\vp) = E^{u|n|s}(\Phi(\vp, h)),
\]
and where $E^n(\vp) = \mathrm{span}(\partial_{h}\Phi(\vp))$.
Then, a finite-time shadow trajectory $\vu^s$ can be found by projecting the perturbations $\Phi(\vu^\epsilon_{i-1}) - \vu^\epsilon_i$ onto the subspaces $E^u$, $E^s$, and $E^n$, and integrating them forward in time along $E^s$, backward in time along $E^u$, and accounting for perturbations in $E^n$ using a shifted time grid defined by $\{\eta_i\}.$
In a sense, this shadow is the metric projection of $\vu^\epsilon$ onto the space of exact orbits of $\Phi$ with respect to a space-time Euclidean norm.
This motivates the Least Squares Shadowing approach discussed in the following subsection.

It should be acknowledged that shadowing has recently become a topic of controversy, with a recent paper even going as far as to say that "we cannot trust the long-time averages generated by numerical simulations of chaotic processes, even when we account for model uncertainties and statistical noise due to finite-time averaging" \cite{CHANDRAMOORTHY2021110389}.
The argument is that while the shadowing lemma guarantees the existence of a shadow trajectory, there is no guarantee that the trajectory will represent the statistics of the system in the same way that a randomly chosen initial condition will.
The work \cite{CHANDRAMOORTHY2021110389} presents several examples where a seemingly innocuous application of shadowing results in finding a shadow which, despite being a true orbit of the system, has a demonstrably different statistical distribution from the expected ergodic statistics.
Thus shadowing should be used with care, since there are still open questions as to when a shadow trajectory can be trusted as a statistical representative of the system.
Despite these concerns, our analysis of the proposed LSR method and subsequent numerical evidence shows that shadowing is a promising potential solution to the PinT scaling problem for chaotic and turbulent systems.

\subsection{Least Squares Shadowing (LSS)}%
\label{sec:Chaos_LSS}

The Least Squares Shadowing (LSS) formulation approximates a shadow trajectory by solving the convex constrained minimization problem
\begin{equation}\label{eqn:lss_min}
    \begin{split}
    &\min_{\vv, \eta} \left\{\frac{1}{2}\sum_{i=0}^{n_t}\| \vv_i-\vu_i\|^2 + \frac{1}{2}\sum_{i=1}^{n_t}\left|\frac{\eta_i}{h_i} - 1\right|^2\right\}, \\
    &\text{s.t. } \vv_i = \Phi(\vv_{i-1}, (1+\eta_i)h), \;\; i = 1, 2, \dots, n_t.
    \end{split}
\end{equation}
Here $\vu$, called the \emph{reference}, takes the role of $\vu^\epsilon$ in the shadowing lemma and resembles a trajectory of $\Phi$, while $\vv$ takes the role of the shadow.
Importantly, Equation~\eqref{eqn:lss_min} does not specify an initial condition for $\vv$, it allows for the distance $\|\vv_0 - \vu_0\|$ to be nonzero provided the trajectories stay close together at later times.
For this reason, LSS is said to relax the initial condition.
Because the sensitivity of chaotic systems on initial data causes the ill-conditioning, this reformulation greatly improves the conditioning of the problem.

In \cite{LSS_PinT}, the authors show that the LSS problem is well conditioned, with condition number approximately proportional to the ratio between the maximum and minimum growth factors $e^{\lambda_0}/e^{\lambda_{n_s}}$, where $\lambda_0$ and $\lambda_{n_s}$ are the greatest positive and negative Lyapunov exponents of the system.
Most importantly, note that this condition number is only dependent on the average growth rates, and not on the length of the time domain.
Thus, \cite{LSS_PinT} proposes that if the LSS problem can be solved parallel-in-time, then it would likely result in a scalable solver for chaotic and turbulent systems.
However, the proposed algorithm is considered too expensive for practical application, since solving the LSS problem for a system typically involves using Newton's method, and thus inversion of an $n_s n_t \times n_s n_t$ SPD block tridiagonal matrix, which, although amenable to space-time multigrid, is a very difficult and expensive problem to solve relative to time stepping, especially for a PDE, where $n_s$ can be large.
Further, LSS requires an initial guess, in the form of the reference trajectory $\vu$, which already must be close to an exact orbit of $\Phi$ for Newton's method to converge, and there is no computationally feasible way to generate this initial guess given in \cite{LSS_PinT}.

In this work, we demonstrate that the LSS solution can be approximated through the PinT solution of small \emph{local} shadowing problems, posed on only a small portion of the time-domain, which are the fundamental compute kernel of LSR.
These local shadowing problems are identical in form to the Multiple Shooting Shadowing (MSS) formulation \cite{BLONIGAN2018447}, and in fact LSR can be derived as a truncation of a particular red-black Gauss-Seidel iteration applied to the first order optimality conditions of MSS as shown (without time dilation) in \cite{VargasDiss}.

By replacing the forward propagation of the local initial condition in FCF with local shadowing problems, the resulting relaxation inherits the favorable properties of the LSS formulation without having to solve a global-in-time optimization problem. Further, as shown in Section~\ref{sec:Contr_Convergence}, LSR converges locally (i.e. when the reference is already close to a real trajectory) to the LSS solution.
We now present our main contributions, including the LSR algorithm.

\section{Contributions}%
\label{sec:Contr}

\newlength\myindent 
\setlength\myindent{2em} 
\newcommand\bindent{%
  \begingroup 
  \setlength{\itemindent}{\myindent} 
  \addtolength{\algorithmicindent}{\myindent} 
}
\newcommand\eindent{\endgroup} 
\newcommand{\deta}{\delta\eta}
\newcommand{\tol}{\varepsilon}

Given an initial guess $\vv^0$ for the solution to Equation~\eqref{eqn:timestepping} and a residual tolerance $\tol$, our goal is to find a discrete orbit $\vv$ that is nearby $\vv^0$ in the sense that $\vv^0_0 \approx \vv_0$ and a sequence of time dilations $\{\eta_i\}_{i=1}^{n_t}$ such that
\begin{equation}\label{eqn:fuzzy_residual}
    \| \vv_i - \Phi(\vv_{i-1}, (1 + \eta_i)h) \| < \tol \text{ for } i = 1:n_t.
\end{equation}
Note that by including perturbations $\eta_i$ which modify the time step size, we are assuming that some error in the initial guess is due to the specification of the time-grid itself, namely phase error.

The fundamental component of the proposed relaxation is the local shadowing update, given in Algorithm~\ref{alg:lsr_update}, which replaces the current guess on a given interval with its local shadow.
Here, we denote by $\vv_{i:i+m}$ the set of state vectors $\{\vv_j\}_{j=i}^{i+m}$.
We also introduce a regularization parameter $\alpha$, which controls the size of the time dilation. 
In a sense, $\alpha$ determines the weight given to the assumed phase error in the space-time norm and can therefore be set heuristically based on our confidence in the initial guess.
\begin{algorithm}
    \caption{$\LS(\vu, \eta)$: local shadowing update}
    \label{alg:lsr_update}
    \begin{algorithmic}
        \State Solve: \begin{equation}\label{eqn:lsr_update} %
            \begin{split}
            \vv, \; \deta = \argmin_{\vv, \deta} \frac{1}{2} \| \vv_{0} - \vu_{0} \|^2 + \frac{1}{2} \| \vv_{m} - \vu_{m} \|^2 + \frac{\alpha^2 \deta^2}{2} 
            \\ \text{ s.t. } \vv_{i} = \Phi(\vv_{i-1}, (1 + \eta_i+\deta)h) \text{ for } i = 1, 2, \dots, m
            \end{split}
        \end{equation}
        \State Update: $\vu_i \gets \vv_i$ for $i = 0:m$, and $\eta_i \gets \eta_i + \deta$ for $i = 1:m$
    \end{algorithmic}
\end{algorithm}

LSR, given in Algorithm~\ref{alg:lsr}, applies the local shadowing update in a red-black fashion to non-overlapping sub-intervals, yielding a relaxation similar to FCF in its memory access pattern.
\algrenewcommand\algorithmicfor{\textbf{parallel for}}
\begin{algorithm}
    \caption{$\LSR_m(\vu, \eta)$: Local Shadowing Relaxation}%
    \label{alg:lsr}
    \begin{algorithmic}
        \For{$i = m, 3m, 5m, \dots, n_t-m$}\Comment{Red points}
            \State $\vu_{i:i+m}, \eta_{i:i+m-1} \gets \LS(\vu_{i:i+m}, \eta_{i:i+m-1})$
        \EndFor
        \For{$i = m, 3m, 5m, \dots, n_t-m$}\Comment{Black points}
            \State $\vu_{i-m:i}, \eta_{i-m:i-1} \gets \LS(\vu_{i-m:i}, \eta_{i-m:i-1})$
        \EndFor
    \end{algorithmic}
\end{algorithm}
\algrenewcommand\algorithmicfor{\textbf{for}}

\subsection{LSR Convergence}%
\label{sec:Contr_Convergence}

In the following we assume without loss of generality that $m = 1$.
For $m > 1$, we could substitute $m$ applications of the time stepping operator, $\Phi^m$, for $\Phi$, taking as our new time grid only every $m$th point, then the rest of the analysis applies.
We also assume that $n_t$ is an even integer, since otherwise we can find an orbit on the first $n_t - 1$ time-points and then get the solution at the final time point with a single application of $\Phi$.

We begin by first defining some terms.
Let $\Vaug = \R^{n_s (n_t+1)} \times \R^{n_t}$ denote the space of all $(\vv, \eta)$, then let $r : \Vaug \to \R^{n_s n_t}$ be the space-time residual function defined by 
\begin{equation}\label{eqn:residual}
    r_i(\vaug) = \vv_i - \Phi(\vv_{i-1}, (1 + \eta_i)h), \;\; i = 1, 2, \dots, n_t.
\end{equation}
Then, the set of all orbits of $\Phi$ is given by 
\begin{equation}
    \ORB = \left\{ \vaug \in \Vaug : r(\vaug) = 0 \right\}.
\end{equation}
After imposing a red-black coloring on the time-grid, we select the red time points using the operator
\begin{equation}
    R = I^{n_t}_\mathrm{even} \otimes I^{n_s},
\end{equation}
where $I^{n_t}_\mathrm{even}$ is the $\lfloor n_t/2 \rfloor \times n_t$ matrix consisting of each odd numbered row of the identity matrix.
The black time points can be selected using the orthogonal complement to $R$,
\begin{equation}
    B = I^{n_t}_\mathrm{odd} \otimes I^{n_s}.
\end{equation}
Finally, let $\Omega_S = \left\{\vaug \in \Vaug : Sr(\vaug) = 0\right\}$, for $S = R, B$.
Assuming $\Phi$ is differentiable in both its arguments, $\RED$ and $\BLK$ are manifolds in $\Vaug$ containing \emph{intermittent orbits} of $\Phi$ that satisfy the residual equation at each red time point and each black time point, respectively.

\begin{figure}[h!]
    \center
    \includegraphics[width=0.8\textwidth]{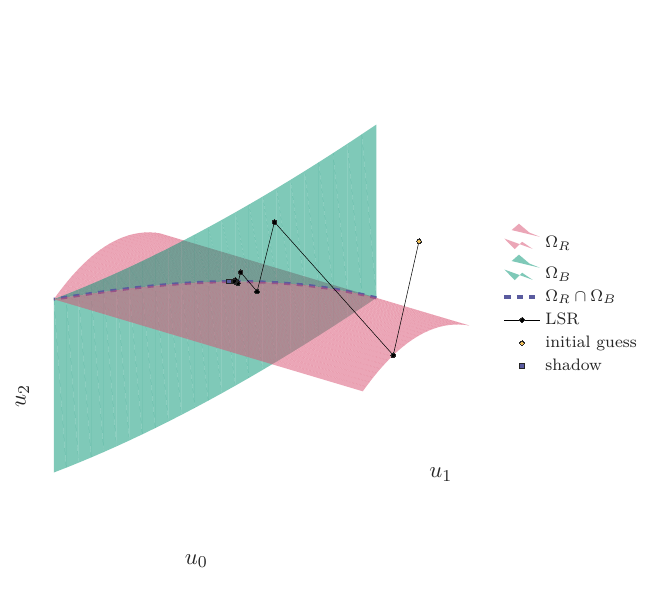}
    \caption{Given an initial guess, LSR converges globally to an orbit which is not necessarily the same as the shadow, and converges locally to the shadow with a linear rate.} %
    \label{fig:projections_cartoon}
\end{figure}

We will now demonstrate that Algorithm~\ref{alg:lsr} is really the method of alternating projections on $\RED$ and $\BLK$, from which it follows that LSR is globally stable with local linear convergence.
Figure~\ref{fig:projections_cartoon} shows a cartoon of the alternating-projections perspective.  
We first establish that LSR is composed of projections.

\begin{lemma}
    The local shadowing update given by equation~\ref{eqn:lsr_update} is a metric projection.
\end{lemma}
\begin{proof}
    For $\vaug \in \Vaug$,
    \begin{equation}
        \|\vaug\|_{\alpha}^2 = \|\vv\|_2^2 + \|\alpha \eta\|_2^2 = \sum_{i=0}^{n_t} \|\vv_i\|_2^2 + \sum_{i=1}^{n_t}\alpha^2 \eta_i^2
    \end{equation}
    defines a norm on $\Vaug$ for any $\alpha > 0$.
    We then see that the minimization in equation~\eqref{eqn:lsr_update}, when applied to the disjoint red intervals is equivalent to
    \begin{equation*}
        \begin{split}
        \min_{(\vv, \eta) \in \Vaug} \|\vv - \vu\|_2^2 + \alpha^2 \|\eta\|_2^2 \\
        \text{s.t. } \vv_i = \Phi(\vv_{i-1}, (1 + \eta_i)h), \; i = 2, 4, 6, \dots, n_t,
        \end{split}
    \end{equation*}
    which is just
    \begin{equation}
        \min_{\vaug \in \RED} \|\vaug - \uaug\|_\alpha^2,
    \end{equation}
    from which we conclude that the minimizer $\vaug_i$ is the $\|\cdot\|_\alpha$-projection of $\uaug$ onto $\RED$.
    Similarly, solving equation~\eqref{eqn:lsr_update} on the disjoint black intervals gives the $\|\cdot\|_{\alpha}$-projection of $\uaug$ onto $\BLK$.
\end{proof}
\begin{remark}
    In contrast, although F and C relaxation are also projections onto $\RED$ and $\BLK$ respectively, they are not in general contractive, and therefore are not metric projections \cite{bauschke2017convex}.
    Because of this, FCF-relaxation is not equivalent to alternating projections, and it does not converge in general.
\end{remark}

The following two definitions are given in \cite{lewis2008alternating}.
\begin{definition}
    The \emph{tangent space} of manifold $M = \{x \in X : f(x) = 0\}$ at point $x \in M$ is given by
    \begin{equation}
        T_M(x) = \ker(Df(x)),
    \end{equation}
    where $Df(x)$ is the Jacobian of $f$ at point $x$.
\end{definition}

\begin{definition}
    Two manifolds $A$ and $B$ embedded in space $X$ with nonempty intersection are \emph{transverse} at a point $x \in A \cap B$ if
    \begin{equation}
        T_A(x) + T_B(x) = X.
    \end{equation}
\end{definition}

\begin{lemma}\label{lem:transverse}
    All orbits of $\Phi$ are contained in the intersection $\RED \cap \BLK = \ORB$, and for each orbit $\vaug \in \ORB$, $\RED$ and $\BLK$ are transverse at $\vaug$.
\end{lemma}
\begin{proof}
    Both facts follow from the construction of $R$ and $B$.
    Let $n = \dim(\Vaug) = n_s(n_t + 1)$, and $d = \dim(\range(r)) = n_s n_t$.
    Since the row spaces of $R$ and $B$, $\range(R^T)$ and $\range(B^T)$, are orthogonal complements to each other, 
    $\range(R^T) \cap \range(B^T) = \ker(R) \cap \ker(B) = \vec{0}$, and 
    $\ker(R) \oplus \ker(B) = \R^d$.
    Therefore,
    \begin{align*}
        \vaug \in \RED \cap \BLK &\iff R r(\vaug) = 0 \text{ and }  Br(\vaug) = 0 \\
        &\iff r(\vaug) = 0 \\
        &\iff \vaug \in \ORB,
    \end{align*}
    from which we conclude $\RED \cap \BLK = \ORB$.

    Now, to prove the second fact, fix $\vaug \in \ORB$ and let $J = \partial r(\vaug) / \partial \vaug$ be the $d \times n$ Jacobian matrix of $r$ at $\vaug$.
    We begin by noting that $J$ has full row rank, since
    \begin{equation}
        \pderiv{r}{\vaug} = \begin{bmatrix}
            \pderiv{r}{\vv} && \pderiv{r}{\eta}
        \end{bmatrix},
    \end{equation}
    and $\partial r / \partial \vv_{1:n_t}$, which is a subset of the columns of $\partial r / \partial \vaug$, is a $d \times d$, square, lower triangular matrix with nonzero diagonal, and is thus full rank. 

    Transversality of $\RED$ and $\BLK$ at $\vaug$ is equivalent to the statement
    \begin{equation}
        \dim\left(\ker(RJ) + \ker(BJ)\right) = n.
    \end{equation}
    We have that
    \begin{align*}
        \dim\left(\ker RJ + \ker BJ\right) &= \dim \ker RJ + \dim \ker BJ - \dim \ker RJ \cap \ker BJ \\
                                           &= \dim \ker RJ + \dim \ker BJ - \dim \ker J,\\
                                           &= n + \rank J - \rank RJ - \rank BJ,\\
                                           &= n,
    \end{align*}
    where the second equality follows from
    \begin{align*}
        \ker RJ \cap \ker BJ &= \{\vaug \in \Vaug : RJ\vaug = 0, BJ\vaug = 0\} \\
                             &= \{\vaug \in \Vaug : J\vaug = 0\},
    \end{align*}
    since $RJ\vaug = BJ\vaug = 0 \iff J\vaug = 0$,
    and the final equality from the fact that $J$ is full rank.
\end{proof}

\begin{figure}[h!]
    \center
    \includegraphics[width=0.6\textwidth]{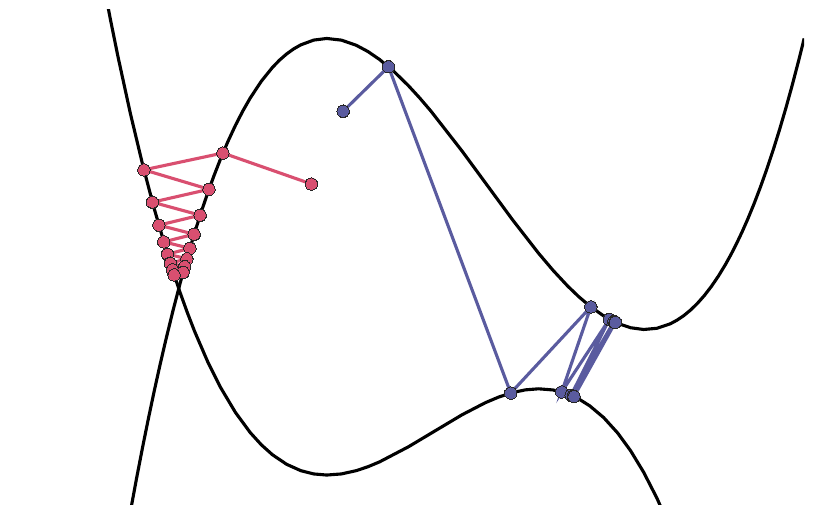}
    \caption{Alternating projections converges locally to the intersection between two manifolds (red, left), but initial iterates far away from the intersection can become trapped in local minima (blue, right).}%
    \label{fig:nonconvex}
\end{figure}

\begin{theorem}\label{thm:lsr_conv}
    Iterates of Algorithm~\ref{alg:lsr} converge stably to an orbit of $\Phi$, and
    locally, the iteration converges to a shadow trajectory with a linear rate given by the cosine squared of the minimum angle between the tangent spaces $T_{\RED}(\uaug^\infty)$ and $T_{\BLK}(\uaug^\infty)$.
\end{theorem}
\begin{proof}
    Let $P_A(\vaug)$ denote the projection of $\vaug$ onto some set $A$, then iteration with $\LSR$ is equivalent to
    \begin{equation}
        \uaug^{k+1} = \LSR(\uaug^k) = P_{\BLK}(P_{\RED}(\uaug^k)),
    \end{equation}
    where $\RED$ and $\BLK$ are transverse at every point in their intersection by Lemma~\ref{lem:transverse}.
    Therefore, applying Theorem~4.3 from \cite{lewis2008alternating}, LSR converges to a point $\uaug^\infty \in \RED \cap \BLK$, with locally linear convergence, and the convergence rate is given by the cosine squared of the Friedrichs angle between $T_{\RED}(\uaug^\infty)$ and $T_{\BLK}(\uaug^\infty)$.
    That is, $\LSR$ converges to a point $(\vu^\infty, \eta^\infty) \in \ORB$ which is an orbit of $\Phi$ on time-grid $\{h_i + \eta^\infty_i\}_{i=0}^{n_t-1}$.
\end{proof}
\begin{remark}
    In general, $\uaug^\infty \neq P_\ORB(\uaug^0)$, however, as $\uaug^0 \to \ORB$, $\uaug^\infty \to P_\ORB(\uaug^0)$, that is, the closer the initial guess $\uaug^0$ is to $\ORB$, the closer the LSR fixed point $\uaug^\infty$ will be to the true shadow $P_\ORB(\uaug^0)$.
\end{remark}
\begin{remark}
    Although this is a surprisingly strong result, it should be emphasized that it only holds locally.
    Since the manifolds $\RED$ and $\BLK$ are not convex subsets of $\Vaug$, if the initial iterate is too far away from $\ORB$, it is possible for the iteration to stall if there exist two points $x \in \RED$ and $y \in \BLK$ that satisfy $P_{\RED}(y) = x$ and $P_{\BLK}(x) = y$ while $x \neq y$.
    In this case, $x$ is \emph{locally} the point in $\RED$ which is closest to $\BLK$.
    This failure case is illustrated by the cartoon in Figure~\ref{fig:nonconvex}.
\end{remark}

\subsection{Residual Convergence Rate and Smoothing}%
\label{sec:Contr_Smoothing}

In the previous section, we saw that LSR is stable and converges locally to a shadow trajectory.
We will now characterize the local convergence rate of LSR and see that it is a smoother with timescale-independent convergence. 
This means that LSR quickly relaxes high-frequency-in-time residual modes and fast-evolving transient modes corresponding to Lyapunov exponents of large magnitude, making LSR a natural complement to geometric MGinT.

\newcommand{\lemin}{\lambda_{\mathrm{min}}}
Because the neutral Lyapunov subspace is satisfactorily dealt with by the time dilation correction for systems having a hyperbolic attractor, the residual convergence is dominated by the non-neutral subspace corresponding to the smallest non-zero Lyapunov exponent. 
This gives us the heuristic bound
\begin{equation}\label{eqn:conv_heuristic}
    \|\vr^{k+1}\| \lessapprox \sech^2(h \lemin)\|\vr^k\|,
\end{equation}
where $\sech$ is the hyperbolic secant and $\lemin = \argmin_{\lambda_j, \lambda_j \neq 0} \{|\lambda_j|\}$ is the smallest non-neutral Lyapunov exponent. 
We call this bound "heuristic" because it is only sharp under a particular norm that we will define below.
Despite this, it still does a good job explaining the convergence observed for the Lorenz system in Section~\ref{sec:Results_LSR}.
Because this heuristic bound does not depend on the length of the simulation or $n_t$, only on the time-averaged Lyapunov exponents, we claim that LSR has \emph{timescale independent convergence}.

In the remainder of this section, we will justify Equation~\eqref{eqn:conv_heuristic} and characterize the convergence of LSR as a smoother.

\newcommand{\bGamma}{\bar{\Gamma}}
\newcommand{\bh}{\bar{h}}
\newcommand{\bsigma}{\bar{\sigma}}
\newcommand{\bSigma}{\bar{\Sigma}}
\newcommand{\blambda}{\bar{\lambda}}
\newcommand{\Gammanorm}[1]{\| #1 \|_{\bGamma^{-1}, \alpha}}

\subsubsection{Smoothing Properties}

We begin by deriving a formula for the local residual propagation of the Red and Black projection operators in a neighborhood of $\ORB$.
\begin{lemma}
    For full-rank, diagonal-in-time matrices $A$ and $B$, let $\|\cdot\|_{A, B}$ be a norm on $\Vaug$ such that
    \begin{equation}
        \|\vaug\|_{A, B}^2 = \sum_{i=0}^{n_t} \|A_i \vv_i\|^2 + \sum_{i=1}^{n_t} |B_i \eta_i|^2.
    \end{equation}
    The metric projection of $\uaug$ onto $\ORB_S$ under the $\|\cdot\|_{A, B}$ norm results in residual propagation 
    \begin{equation}\label{eqn:rprop_S}
        r(P_{\ORB_S}(\uaug)) = [I - J W^{-1} J^T S^T (SJW^{-1} J^T S^T)^{-1} S] r(\uaug) + \BigO{\|r(\uaug)\|^2},
    \end{equation}
    where $W = \begin{bmatrix} AA^T & 0 \\ 0 & BB^T \end{bmatrix}$, and $J = \pderiv{r}{\vaug} = \begin{bmatrix} \pderiv{r}{\vv} & \pderiv{r}{\eta}\end{bmatrix}$ is the Jacobian of the residual function in Equation~\ref{eqn:residual}.
\end{lemma}
\begin{proof}
    The $\|\cdot\|_{A, B}$-projection of $\uaug$ onto $\Omega_{S}$ is given by
    \begin{equation}\label{eqn:ABnormProj}
        \argmin_{\vaug} \|\vaug - \uaug\|^2_{A, B} \; \text{ s.t. } \; S r(\vaug) = 0,
    \end{equation}
    for which we can write the Lagrangian
    \begin{equation}
        \mathcal{L}(\vaug, \lambda) = \frac{1}{2} \| \vaug - \uaug \|_{A, B}^2 + \lambda^T S r(\vaug).
    \end{equation}
    Then, the KKT conditions for Equation~\eqref{eqn:ABnormProj} are
    \begin{align*}
        \nabla_{\vaug} \mathcal{L}  &= W(\vaug - \uaug) + J^T S^T \lambda = 0, \text{ and } \\
        \nabla_{\lambda} \mathcal{L} &= 0,
    \end{align*}
    where $W = \begin{bmatrix} AA^T & 0 \\ 0 & BB^T \end{bmatrix}$, and $J = \pderiv{r}{\vaug} = \begin{bmatrix} \pderiv{r}{\vv} & \pderiv{r}{\eta}\end{bmatrix}$.

    \newcommand{\rzero}{r_{\uaug}}
    Define the function $g(\vaug, \lambda) = (\nabla_{\vaug} \mathcal{L}, \nabla_{\lambda} \mathcal{L})$, then given any point $\uaug'$ such that $S r(\uaug') = 0$, the Jacobian of $g$ at this point,
    \begin{equation}
        \left.\pderiv{g}{(\vaug, \lambda)}\right|_{\uaug'} = \begin{bmatrix}
            W   & J^T S^T \\
            S J & 0
        \end{bmatrix},
    \end{equation}
    is invertible.
    Therefore, by the implicit function theorem there exists a neighborhood around $\uaug'$ such that $\vaug$ and $\lambda$ are each functions of the vector $\rzero = r(\uaug)$, and
    \begin{align*}
        \left.\pderiv{(\vaug, \lambda)}{\rzero}\right|_{\uaug'} &= -\left[\left.\pderiv{g}{(\vaug, \lambda)}\right|_{\vu'}\right]^{-1} \left.\pderiv{g}{\rzero}\right|_{\uaug'} \\
                                        &= -\begin{bmatrix}
                                                W   & J^T S^T \\
                                                S J & 0
                                            \end{bmatrix}^{-1} \begin{bmatrix}
                                                0 \\ S
                                        \end{bmatrix} \\
                                        &= \begin{bmatrix}
                                            -W^{-1} J^T S^T (SJW^{-1} J^T S^T)^{-1} S \\ 
                                            (SJW^{-1} J^T S^T)^{-1} S
                                        \end{bmatrix},
    \end{align*}
    from which we see that
    \begin{equation}
        \left.\pderiv{\vaug}{\rzero}\right|_{\uaug'} = -W^{-1} J^T S^T (SJW^{-1} J^T S^T)^{-1} S.
    \end{equation}
    To get the residual propagator $E_S$, we must find the Jacobian of the residual after relaxation with respect to the residual before relaxation at the fixed point $\uaug'$, from which we get the projection operator
    \begin{equation}
        E_S = \left[\pderiv{}{\rzero} r(\vaug)\right]_{\uaug'} = I + J \pderiv{\vaug}{\rzero} = I - J W^{-1} J^T S^T (SJW^{-1} J^T S^T)^{-1} S.
    \end{equation}
\end{proof}
\begin{corollary}\label{cor:rb_prop}
    For any orbit $\uaug' \in \ORB$, such that $r(\uaug') = 0$, this analysis holds with both $S=R$ and $S=B$. 
    Then, the residual propagator for red-black LSR is given by $E_B E_R$.
\end{corollary}
\begin{remark}
    Unfortunately, $\|E_B E_R\|$ is not bounded above by $1$ in general.
    This does not contradict Theorem~\ref{thm:lsr_conv}; LSR does locally converge monotonically in terms of the error norm, but this is no guarantee that the residual will converge monotonically.
    However, if we restrict the residual propagator to only the red time points, we can instead analyze the matrix $E = R E_B E_R R^T$, and as we will see, this matrix does have $\|E\| < 1$.
    This is valid because although the \emph{initial} residual norm may be non-zero at the black time points, after the first and every subsequent iteration of LSR, it will hold true.
    This illustrates that although the first LSR iteration may cause an increase, asymptotically, the residual norm converges monotonically. 
\end{remark}

Now, we examine the eigenspectrum of the residual propagator under a particular space-time norm that diagonalizes the Jacobian $J$ in space and homogenizes the coefficients in time.
This leads us to the heuristic bound in Equation~\eqref{eqn:conv_heuristic} and illustrates the geometric smoothing properties of LSR.

\newcommand{\bJ}{\bar{J}}
\newcommand{\bE}{\bar{E}}

\begin{theorem}\label{thm:lsr_smoothing}
    Let $\Phi : \R^{n_s + 1}$ be the $C^1$ flow map for $\vu'(t) = \vf(\vu(t))$ discretized on $n_t+1$ time points with uniform step size $h$.
    Assume $\Phi$ has a hyperbolic attractor, with Lyapunov exponents $\lambda_j$ for $j = 1, 2, \dots, n_s$, then for any initial point $\vu_0 \in \R^{n_s}$ such that $f(\vu_0) \neq 0$, let $j_N$ be the index of the neutral subspace such that $\lambda_{j_N} = 0$.
    There exist invertible, time-dependent coordinates $\bGamma_i$ such that, with time dilation regularization $\alpha = \alpha_0 / (h \|\vf(\vu_0)\|)$ and under the $\|\cdot\|_{\bGamma^{-1}, \alpha}$-norm, LSR (Algorithm~\ref{alg:lsr}) has restricted linearized residual propagator $E = R E_B E_R R^T$ that is similar to the matrix 
    \begin{equation}\label{eqn:ebar_blocks}
        \bE = \begin{bmatrix}
            1 & 1 \\
            1 & 2 & 1 \\
            & \ddots & \ddots & \ddots \\
            & & 1 & 2 & 1 \\
            & &   & 1 & 1
        \end{bmatrix} \otimes
        \diag_j\left\{\frac{4e^{2h\lambda_j}}{\left(1 + e^{2h\lambda_j} + \frac{\ind(j, j_N)}{\alpha_0^2}\right)^2}\right\}
    \end{equation}
    where $\ind(j, j_N) = 1$ if $j = j_N$ and $0$ otherwise.
    $\bE$ has eigenvectors 
    \begin{equation}\label{eqn:residual_eigvecs}
        \vv_{k,i} = \sin\left(\frac{\left(i - \frac{1}{2}\right)k\pi}{n_t}\right),
    \end{equation}
    and eigenvalues
    \begin{equation}\label{eqn:residual_rates}
        \mu_{j,k} = \frac{e^{2h\lambda_j}}{\left(1 + e^{2h\lambda_j} + \frac{\ind(j, j_N)}{\alpha_0^2}\right)^2} \left(2 + 2\cos\,\frac{k \pi}{n_t}\right).
    \end{equation}
    Then, for $\alpha_0$ small enough, the asymptotic residual convergence rate of LSR is bounded by
    \begin{equation}\label{eqn:rconv_bound}
        \max_{k, j} \mu_{j,k} < \max_{j \neq j_N} \frac{4e^{2h\lambda_j}}{\left(1 + e^{2h\lambda_j}\right)^2} = \sech^2(h\lemin).
    \end{equation}
\end{theorem}

As discussed in the proof below, the coordinates $\bGamma_i$ are the covariant Lyapunov vectors scaled in order to homogenize the local Lyapunov growth factors in time.
Thus, the spatial blocks $E_j$ are the residual propagators for the distinct Lyapunov subspaces, and in particular, $E_{j_N}$ is the residual propagator in the neutral subspace which is tangent to the flow $f(\vu_i)$.

Based on the eigenvalues $\mu_{j,k}$ in Equation~\eqref{eqn:residual_rates}, similar to FCF relaxation, which converges fastest for very stiff modes, we should expect LSR to converge fastest for residual modes corresponding to very stable or very unstable subspaces having large positive or negative Lyapunov exponent.
This strengthens the interpretation of LSR as a bidirectional FCF relaxation, allowing stable modes to decay forward in time, and unstable modes to decay backward in time. 
Since this bound takes its maximum when $\lemin = 0$, we expect LSR to converge slowest for neutral or near-neutral manifolds with vanishing Lyapunov exponent.
For the true neutral subspace, where $\lambda_{j_N} = 0$, we have $\mu_{j_N, k} = 0 + \BigO{\alpha_0^4}$ for small $\alpha_0$, meaning that the convergence in the neutral subspace is dominated by the time dilation correction.

Observe also that $\mu_{j,k}$ vanishes for large wavenumbers $k$ and attains its maximum over $k$ for $k=1$.
Thus we should expect LSR to damp geometrically oscillatory modes quickly and smooth modes slowly.
It is for this reason that we call LSR a smoother, since it damps transient, high-frequency modes of the residual efficiently while leaving slow, low-frequency modes nearly untouched.
Fortunately, the latter modes are well-approximated on a coarse time grid, indicating that LSR complements geometric coarsening.  
\begin{proof}

Let $\{\Gamma_i\}_{i=1}^n$ be the sequence of matrices of normalized covariant Lyapunov vectors with respect to $\vu$, such that for $i = 0, 1, 2, \dots, n_t - 1$,
\begin{equation}
    \partial_{\vu_i} \Phi(\vu_i, h) \Gamma_i = \Gamma_{i+1} \Sigma_i,
\end{equation}
where $\Sigma_i$ is diagonal, with real, non-negative diagonal elements $\sigma_{i,j} = e^{h_i \lambda_{i, j}}$.
Then, $\lambda_{i,j}$ is the $j$th local Lyapunov exponent at time point $i$, and the time averages $\blambda_j = \lim_{n_t \to \infty}\frac{1}{T_f}\sum_{i=1}^{n_t} \lambda_{i, j} h_i$ are the Lyapunov exponents~\cite{lyap_vecs}.

Let $\bsigma_j = \lim_{n_t \to \infty}\left(\prod_{i=1}^{n_t} \sigma_{i,j}\right)^{1/n_t}$, then
\[
    \bsigma_j = \lim_{n_t \to \infty}\exp\left(\frac{T_f}{n_t}\frac{1}{T_f}\sum_{i=1}^{n_t} \lambda_{i, j} h_i \right) = e^{\bh \blambda_j},
\]
where $\bh = \lim_{n_t, T_f \to \infty} T_f / n_t$ is the average time step size.
Thus, the geometric average of the growth rates $\bsigma_j$ depends on the Lyapunov exponents $\blambda_j$.
Now, let $\bSigma$ be the diagonal matrix with diagonals $\bsigma_j$. 
Since $\bSigma$ is invertible, we can scale the columns of each $\Gamma_i$, yielding $\bGamma_i = \Gamma_i D_i$, where
\begin{equation}\label{eqn:floquet_scaling}
\begin{split}
    D_0 &= I \\
    D_i &= \Sigma_{i-1} D_{i-1} \bSigma^{-1}, \; \text{ for } i = 1, 2, \dots, n_t,
\end{split}
\end{equation}
so that
\begin{equation}
    \partial_{\vu_i} \Phi(\vu_i) \bGamma_i = \bGamma_{i+1} \bSigma.
\end{equation}
Finally, given $\alpha > 0$, choose $\alpha_0 = \alpha /(h \|\partial_h \Phi(\vu_{0}, h)\|)$, then let $\Gammanorm{\cdot}$ be the norm on $\Vaug$ given by
\begin{equation}
    \|\vaug\|^2_{\bGamma^{-1}, \alpha} = \sum_{i=0}^{n_t} \|\bGamma_i^{-1} \vv_i\|^2 + \sum_{i=1}^{n_t} \alpha_0 |\eta_i|^2
\end{equation}
In these coordinates, the Jacobian of the time-stepping residual, Equation~\eqref{eqn:residual}, is diagonalized in space and made uniform in time, such that
\begin{equation}\label{eqn:Jbar}
\begin{split}
    \bar{J} &= \bGamma_{1:n_t}^{-1} \begin{bmatrix} \pderiv{r}{\vv} & \pderiv{r}{h} \end{bmatrix} 
    \begin{bmatrix}
        \bGamma_{0:n_t} &   \\ & \alpha_{1:n_t}^{-1} \\
    \end{bmatrix} \\
    &= \begin{bmatrix} 
        -\bSigma & I & & & & -\frac{1}{\alpha}e_{j_N} \\
        & -\bSigma & I & & & & -\frac{1}{\alpha}e_{j_N} \\
        & & \ddots & \ddots & & & & \ddots \\
        & & & -\bSigma & I & & & & -\frac{1}{\alpha}e_{j_N} \\
    \end{bmatrix},
\end{split}
\end{equation}
where $e_{j_N}$ is the $j_N$th column of the identity matrix.

The $-1/\alpha e_{j_N}$ terms in Equation~\eqref{eqn:Jbar} require a bit of work.
Differentiating the flow identity $\Phi(\Phi(\vu_{i-1}, h_1), h_2) = \Phi(\Phi(\vu_{i-1}, h_2), h_1)$ with respect to $h_1$ and setting $h_1 = h_2 = h$ yields the identity
\begin{equation}\label{eqn:flow_identity}
    \left[\pderiv{}{\vu}\Phi(\vu_{i}, h)\right] \pderiv{}{h}\Phi(\vu_{i-1}, h) = \pderiv{}{h}\Phi(u_{i}, h).
\end{equation}
This shows that the normalized flow directions $\gamma_i = \vf(\vu_i)/\|\vf(\vu_i)\|$ are covariant Lyapunov vectors, since for a flow map $\partial_h \Phi(\vu_{i-1}, h) = \vf(\vu_i)$ by definition.
The associated local growth factor follows from Equation~\eqref{eqn:flow_identity}, since
\begin{equation*}
    \left[\pderiv{}{\vu}\Phi(\vu_{i+1}, h)\right]\gamma_i = \frac{\|\vf(\vu_{i+1})\|}{\|\vf(\vu_i)\|}\gamma_{i+1},
\end{equation*}
and therefore the Lyapunov exponent associated with $\gamma_i$ is 
\begin{align*}
    \blambda_{\gamma} &= \lim_{n_t \to \infty}\ln\left(\left(\prod_{i=0}^{n_t}\frac{\|\vf(\vu_{i+1})\|}{\|\vf(\vu_i)\|}\right)^{1/n_t}\right) \\
                   &= \lim_{n_t \to \infty} \frac{1}{n_t}\ln\left(\frac{\|\vf(\vu_{n_t})\|}{\|\vf(\vu_0)\|}\right) \\
                   &= 0,
\end{align*}
assuming $\|\vf(\vu_i)\|$ does not vanish as $i \to \infty$.
This proves that $\mathrm{span}(\gamma_i)$ is the neutral Lyapunov subspace, which is unique and one-dimensional for a flow near a hyperbolic attractor \cite{Pilyugin1999}, and therefore $\gamma_i$ is exactly equal to the $j_N$th column of $\Gamma_i$.
Now, applying induction in the time index $i$, along with $\sigma_{i,j_n} = \|\vf(\vu_{i+1})\|/\|\vf(\vu_{i})\|$, the scaling for the neutral subspace given by Equation~\eqref{eqn:floquet_scaling} is $d_{i,j_N} = \|\vf(\vu_{i})\|/\|\vf(\vu_0)\|$.
Finally,
\begin{align*}
    \frac{1}{\alpha} \bGamma_{i+1}^{-1} \pderiv{}{\eta_i}\left[\Phi(\vu_{i-1}, (1 + \eta_i)h)\right] &= \frac{h \|\vf(\vu_i)\|}{\alpha} D_i^{-1}\Gamma_i^{-1} \gamma_i \\
    &= \frac{h\|\vf(\vu_i)\|}{\alpha_0 h\|\vf(\vu_0)\|} \frac{\|\vf(\vu_0)\|}{\|\vf(\vu_i)\|} e_{j_N} \\
    &= \frac{1}{\alpha_0}e_{j_N}.
\end{align*}

From Equation~\eqref{eqn:rprop_S}, the residual propagator associated with the $\Gammanorm{\cdot}$ metric projection onto $\ORB_S$ is given by
\begin{align*}
    E_S &= I - J W^{-1} J^T S^T (SJW^{-1} J^T S^T)^{-1} S \\
        &= I - \bGamma_{1:n_t}\bJ \bJ^T\bGamma_{1:n_t}^T S^T (S \bGamma_{1:n_t} \bJ \bJ^T \bGamma_{1:n_t}^T S^T)^{-1} S \\
        &= I - \bGamma_{1:n_t}\bJ \bJ^T\bGamma_{1:n_t}^T \bGamma_{1:n_t}^{-T} S^T (S  \bJ \bJ^T  S^T)^{-1} S \bGamma_{1:n_t}^{-1}\\
        &= \bGamma_{1:n_t}\left(I - \bJ \bJ^T S^T (S  \bJ \bJ^T  S^T)^{-1} S\right) \bGamma_{1:n_t}^{-1}\\
        &= \bGamma_{1:n_t} \bE_S \bGamma_{1:n_t}^{-1}.
\end{align*}
Then, by Corollary~\ref{cor:rb_prop}, the residual propagator at any fixed point in $\ORB$ is given by 
\begin{equation}
    E = R E_B E_R R^T = \bGamma_R R \bE_B \bE_R R^T \bGamma_R^{-1},
\end{equation}
where $\bGamma_R = R \bGamma_{1:n_t} R^T.$
Therefore, $E$ is similar to the matrix $\bE = R \bE_B \bE_R R^T$, so $\|E\|_2 = \|\bE\|_2$.

The matrix $\bE$ is given in Equation~\eqref{eqn:ebar_blocks}.
The eigenvectors and eigenvalues given in Equation~\eqref{eqn:residual_eigvecs} and Equation~\eqref{eqn:residual_rates} then follow from a standard analysis.

We have so far proved that $\|E\|_2 = \|\bE\|_2$. The asymptotic convergence bound follows from
\begin{equation}
    \|\bE\|_2 = \max_{j, k} \mu_k(\lambda_j) < \max_{j \neq j_N} \frac{4e^{2h\lambda_j}}{(1 + e^{2h\lambda_j})^2} = \sech^2(h\lemin),
\end{equation}
where $\alpha_0$ is chosen small enough so that convergence in the non-neutral subspaces dominates.

\end{proof}

\subsubsection{Practical Considerations}

For many chaotic systems, the local growth factors $\sigma_{i,j}$ are typically not well approximated by their long-time averages, and the local Lyapunov exponents may in fact change sign over the course of a simulation.
The covariant Lyapunov vectors $\Gamma_i$ are also not in general orthogonal, and may be arbitrarily ill-conditioned if distinct perturbation directions become nearly aligned.
This can happen in systems with intermittent dynamics, near transitions between chaotic and non-chaotic behavior, and in ergodicity breaking systems \cite{lyap_vecs}.
This means that the $\Gammanorm{\cdot}$ used in the proof of Theorem~\ref{thm:lsr_smoothing} may in fact distort space a great deal.
As discussed in Section~\ref{sec:Contr_Convergence}, the local convergence rate of LSR is given by the cosine squared of the minimum angle between two certain tangent spaces. 
A simple calculation shows the effect of our change of basis on the angles between subspaces, giving the very pessimistic bound 
\begin{equation}
    \cos^2(\theta) \leq 1 - \frac{1 - \cos^2(\theta_{\bGamma})}{\kappa^2} = 1 - \frac{\operatorname{tanh}^2(h\lemin)}{\kappa^2},
\end{equation}
where $\theta$ and $\theta_{\bGamma}$ are an angle under the Euclidean and $\Gammanorm{\cdot}$ norms, respectively, and $\kappa$ is the condition number of $\bGamma$.
When $\kappa$ is large, this bound approaches 1, and our heuristic bound apparently becomes useless.
Despite this, the $\mu_k$ seem to adequately predict convergence for the chaotic Lorenz system, as seen in Section~\ref{sec:Results_LSR}.

Interestingly, the breakdown of this bound due to ill-conditioning of the $\Gamma_i$ can sometimes be interpreted physically.
In non-uniformly hyperbolic chaotic systems, there may be points on the attractor where stable and unstable directions become nearly colinear, called \emph{homoclinic tangencies}, resulting in $\Gamma_i$ which are arbitrarily ill-conditioned in a neighborhood of these points\cite{lyap_vecs}. %
Notably, since standard shadowing relies on uniform hyperbolicity, the loss of LSR convergence may reflect a failure of the assumptions under which the shadow is guaranteed to exist, and may indicate that a suitable shadow does not exist~\cite{Pilyugin1999}.

\section{Results}%
\label{sec:Results}

For the following experiments we consider the chaotic Lorenz system \cite{lorenz1984irregularity} which is a 3-dimensional system of ODEs given by
\begin{equation}\label{eqn:Lorenz}
    \begin{array}{l}
        \deriv{x}{t} = \sigma (y - x), \\
        \deriv{y}{t} = x(\rho - z) - y, \\
        \deriv{z}{t} = xy - \beta z.
    \end{array}
\end{equation}
With the classical parameter values $\sigma = 28$, $\rho = 10$, and $\beta = 8/3$, the Lorenz system has one dimensional unstable and stable Lyapunov manifolds with exponents $\lambda_1 \approx 0.9$ and $\lambda_3 \approx -14$, respectively.
Using the Lyapunov time unit $T_\lambda = \log(10)/\lambda_1$, as defined above, we discretize Equation~\eqref{eqn:Lorenz} on a uniform time-grid with spacing $h = T_\lambda/2^{10} \approx 0.0025$ using the second order implicit Crank-Nicholson scheme.
The length of the time domain varies in each experiment, but is always chosen to be some integer multiple of $T_\lambda$.

In the following, Algorithm~\ref{alg:lsr_update} is implemented approximately using a single Gauss-Newton step.
That is, the full nonlinear projection is not used, but instead Equation~\eqref{eqn:lsr_update} is linearized, and the linearized equation is solved for the update.
The LSR update is then followed by F-relaxation to ensure that the residual equation, Equation~\ref{eqn:residual}, is exactly satisfied at F points.
The actual linearized LSR update used is given in Algorithm~\ref{alg:lsr_lin} in Appendix~\ref{apx:Algs}.

Empirically, we observe no degradation in the convergence of LSR when using the linearized update, and practically, solving the linearized system once is much cheaper than the multiple iterations required for convergence of the full Gauss-Newton method.
Inexact solution of nonlinear systems is common in the literature and often critical for efficient simulation \cite{Byrd2008InexactSQP}.
This is similar to our heuristic use of the one-step Gauss-Newton LSR scheme as a sufficient step in a broader nonlinear algorithm.

Convergence is measured in each experiment using the maximum over all time steps of the Euclidean norm in space of the residual, denoted $\| \vr \|_{\infty, 2} = \max_{i} \|\vr_i\|_2$.

We begin with a demonstration of the stability and uniform convergence of LSR on its own, followed by a convergence study of F-cycle multigrid that illustrates the potential for a practical optimal scaling multigrid solver for chaotic systems.
Finally, we apply the algorithm to a data assimilation task, hinting at the potential for a more general solver for inverse problems involving chaotic dynamics. 

\subsection{LSR Convergence}%
\label{sec:Results_LSR}

For this experiment, a trajectory of the Lorenz system is first generated using sequential time stepping, then that trajectory is perturbed with Gaussian random noise.
This results in an initial residual with norm $\left\|\vr^0\right\|_{\infty, 2} = \mathcal{O}(1)$, where the two norm of the residual has a flat profile in time.
Then, LSR is applied to the perturbed trajectory for 1000 iterations, with time dilation regularization parameter $\alpha = 0.5$.
We repeat this experiment with the same initial guess, but using FCF.

\begin{figure}[h!]
    \center
    \begin{subfigure}[t]{0.9\textwidth}
        \center
        \includegraphics[width=\textwidth]{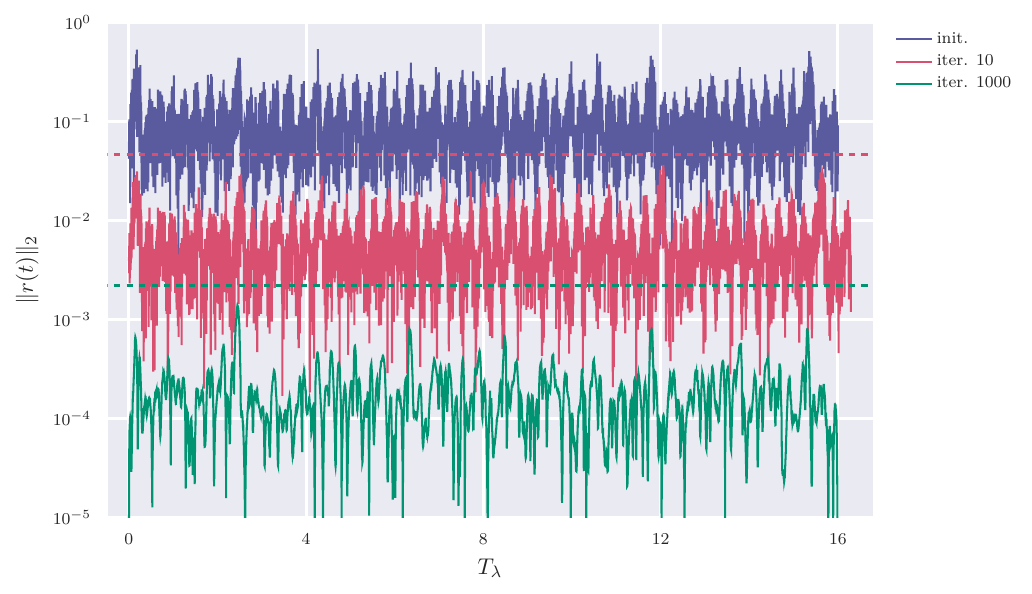}
        \caption{The residual norm as a function of simulation time}\label{fig:lsr_uniform}
    \end{subfigure}
    \begin{subfigure}[t]{0.48\textwidth}
        \center
        \includegraphics[width=\textwidth]{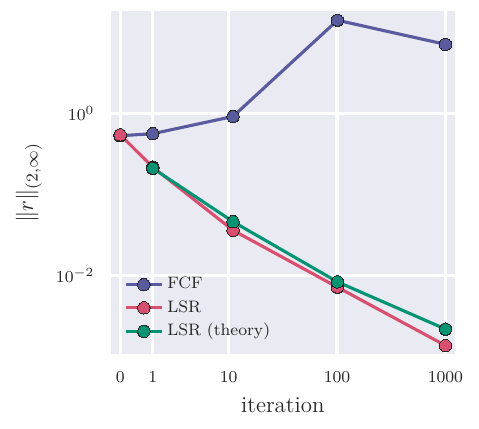}
        \caption{A comparison of LSR residual convergence with theory and with FCF}\label{fig:compare1lvl}
    \end{subfigure}
    \begin{subfigure}[t]{0.48\textwidth}
        \center
        \includegraphics[width=\textwidth]{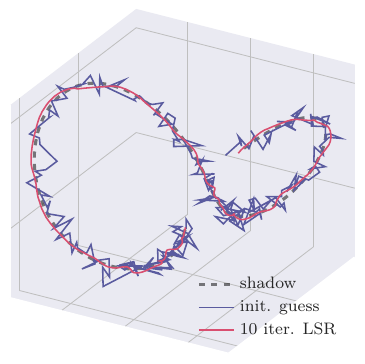}
        \caption{A section of the trajectory}\label{fig:smoothing}
    \end{subfigure}
    \caption{Residual convergence for LSR and FCF over a time domain of $16 T_\lambda$. The smoothing property of LSR means that errors that are lower energy take proportionally longer to converge, such that every tenfold reduction in the residual requires roughly an order of magnitude more iterations than the last. The dashed horizontal lines in (a) correspond to the "LSR (theory)" dataset in (b), which are numerically computed upper bounds based on the theoretical convergence rates given by Equation~\eqref{eqn:residual_rates}.
    (b) confirms the usefulness of our LSR theory and shows the failure of FCF relaxation for chaotic dynamics.
    (c) demonstrates that LSR quickly relaxes noise in the initial trajectory.}%
    \label{fig:lsr1lvl}
\end{figure}

Figure~\ref{fig:lsr1lvl} presents the results of this experiment.
We observe in Figure~\ref{fig:lsr1lvl} that although convergence is slow, it is uniform in time, except perhaps near the beginning and end of the simulation, where convergence appears marginally faster.
Since we have observed that this convergence remains uniform even for extremely long simulations, we hypothesize that LSR will converge to a given residual tolerance in a number of iterations independent of the length of the simulation.
This convergence is contrasted with FCF-relaxation in Figure~\ref{fig:compare1lvl}, where we observe that FCF diverges for the first 100 iterations before stagnating.

The dashed horizontal lines plotted in Figure~\ref{fig:lsr_uniform} and the "theoretical" LSR residual history shown in Figure~\ref{fig:compare1lvl} are computed numerically assuming that the residual convergence of LSR follows Equation~\eqref{eqn:residual_rates} for the sine modes in Equation~\eqref{eqn:residual_eigvecs} in the unstable manifold, which for the Lorenz system is the manifold having the smallest nonzero Lyapunov exponent.
Despite not being strict bounds, in this experiment, these values appear to be good predictions of the actual residual convergence, supporting the heuristic bound given in Equation~\eqref{eqn:conv_heuristic}.

\subsection{Multigrid in Time (MGinT)}%
\label{sec:Results_MGinT}

As established above, LSR is especially well suited for use as a smoother for MGinT.
This is because LSR converges quickly for precisely the modes that are difficult to resolve on a coarse grid.
Namely modes that are high-frequency in time and evolve over short time scales.
Coarsening the problem in time has the effect of making low-frequency modes appear at relatively higher-frequencies on the coarse grid, where LSR can more effectively damp them. 
Coarsening also increases the time-step size, magnifying the local Lyapunov growth factors $\sigma_j = e^{h\lambda_j}$ and therefore accelerating the convergence of LSR.
These effects motivate the application of geometric multigrid.
We hypothesize that a full multigrid scheme utilizing LSR, which begins with relaxation on a very coarse grid and then proceeds to apply V-cycle multigrid on increasingly finer grids, will yield an algorithm that converges quickly on all space-time scales.

Our multigrid algorithm is equivalent to MGRIT \cite{MGRIT14} with two minor modifications.
First, since the time dilation can change on coarse grids, we implemented nearest-neighbor prolongation and restriction operators for $\eta$ to allow coarse-grid correction of the time dilation to occur.
Second, MGRIT typically uses sequential time stepping to solve the system on the coarsest grid, however, this is not stable for chaotic systems \cite{Vargas2023Chaos}, so we replace the coarse-grid solve with LSR.
This has the added benefit of removing the only remaining serial-in-time component of the algorithm.
The full LSR-MGinT algorithm is given in Algorithm~\ref{alg:vcycle} in Appendix~\ref{apx:Algs}.

There are a few more considerations that were important to produce these results.
First, we observed that LSR is unstable for small values of $\alpha$ when the residual is large, so for stability we used
\begin{equation}
    \alpha_k = \max \left(\alpha_0, (1000\|r^{k-1}\|_{\infty, 2})^2\right)
\end{equation}
as the parameter for iteration $k$, with $\alpha_0 = 10^{-1}$. In our experiments this selects $\alpha_k$ large enough to prevent instability while still allowing for fast asymptotic convergence when the residual is small.
We further improved stability by interpolating the trajectory back to a uniform time-grid after every iteration.
This regridding is done parallel-in-time by integrating the solution values on the dilated grid forward to the nearest points in the uniform grid using $\Phi$.

Second, we observed that applying overrelaxation to LSR greatly improved the asymptotic convergence of the multigrid algorithm, although it causes instability during early iterations when the residual is large.
Therefore, we used a factor of
\begin{equation*}
    \omega_k = 1 + \frac{1}{2}\max\left(0, \tanh\left(-3 - \log_{10}\left(\|r^{k-1}\|_{\infty, 2}\right)\right)\right)
\end{equation*} 
for overrelaxation.
This smoothly transitions from a factor of $1$ to a factor of $1.5$ as the residual norm converges.
The effect of this overrelaxation is dramatic, and can be seen in Figure~\ref{fig:rand_residual} as an acceleration in the convergence rate as the residual norm drops below $\sim 10^{-3}$.
The implementation of the overrelaxation is given in Algorithm~\ref{alg:lsr_lin} in Appendix~\ref{apx:Algs}.

We used a coarsening factor of two in time to generate the multigrid hierarchies for the following experiments, and we used two iterations of LSR as the smoother whenever we visited a grid in the hierarchy.

\subsubsection{Coarse-solve initialization}

\begin{figure}[h!]
    \center
    \begin{subfigure}[t]{0.48\textwidth}
        \includegraphics[width=0.9\textwidth]{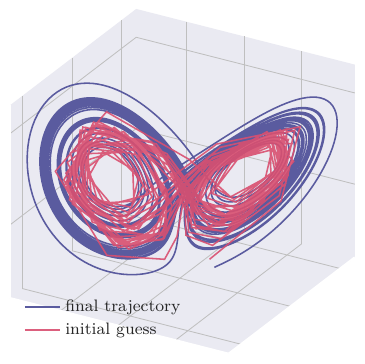}
        \caption{Phase space plot}\label{fig:FMG_phasespace}
    \end{subfigure}
    \begin{subfigure}[t]{0.48\textwidth}
        \includegraphics[width=0.9\textwidth]{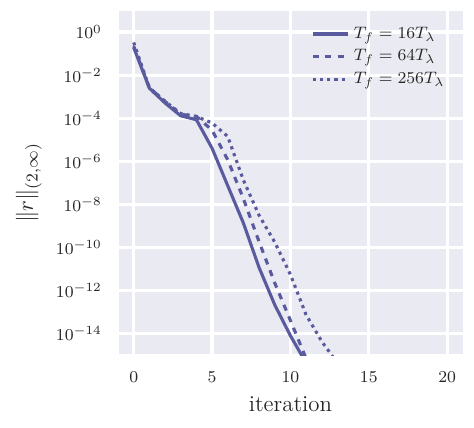}
        \caption{Residual convergence}\label{fig:FMG_residual}
    \end{subfigure}
    \caption{Multigrid convergence from a coarse Lorenz trajectory. Subfigure (a) demonstrates that MGinT with LSR relaxation yields a robust solution despite a poor initial guess. Subfigure (b) shows residual convergence history of F-cycle multigrid with LSR for three Lorenz trajectories of different lengths. Solid: $16 T_\lambda$, $n_t = 2^{14}$; dash: $64 T_\lambda$, $n_t = 2^{16}$; dot: $256 T_\lambda$, $n_t = 2^{18}$. Note that the iteration count is independent of the simulation length indicating algorithm scalability not seen in prior parallel-in-time methods for chaotic dynamics.}
    \label{fig:FMG_convergence}
\end{figure}

We examine the solver's performance in solving an initial value problem (IVP).
For this, we choose the initial condition $\vu_0 = (3, 5, 7)$, which is a point far away from the surface of the strange attractor, and we produce a trajectory using the full multigrid algorithm.  
The initial guess is generated by numerically solving the IVP from $\vu_0$ on the coarsest grid using sequential time stepping  (plotted in Figure~\ref{fig:FMG_phasespace}).
This coarse solution is interpolated to the finest grid using the "up cycle", that is the second half of the V-cycle which successively smooths the trajectory before interpolating it to the next finest grid until the fine grid is updated.

These results are presented in Figure~\ref{fig:FMG_convergence}.
We observe from Figure~\ref{fig:FMG_residual} that for the coarse initialization, the multigrid algorithm converges rapidly and robustly.
Critically, the number of multigrid iterations required to reach a given tolerance only grows by $\sim$2 iterations for a 16$\times$ increase in time domain length, indicating near timescale independence.
Because the multigrid algorithm consists of only parallel-in-time relaxation, with no sequential coarse-grid solve, and the number of levels is fixed independent of the length of the simulation, the flat iteration counts indicate that, given an initial guess of this quality, we can expect near-optimal scaling when deploying this algorithm in parallel.
However, since the initial guess is produced using sequential time stepping on a coarse grid with a fixed step size, if we also count this in the cost of the algorithm, the timescale dependence returns and scaling is \BigO{n_t}.

Figure~\ref{fig:FMG_phasespace} illustrates how robust the algorithm is, since the initial guess is clearly quite far from the converged trajectory.
However, we also observe that the final trajectory deviates from the initial guess in its initial condition. 
Despite the initial guess having the exact initial condition $(3, 5, 7)$, the final trajectory has an initial condition near $(3.5, 5.6, 5.2)$.
This is to be expected, since the algorithm is based on shadowing, but this is a significant deviation which may or may not be important, depending on the application.

\subsubsection{Random Initialization}

For some applications, it is often sufficient to produce a representative trajectory with little importance placed on its exact initial conditions.
For this purpose, we repeat the experiment from the previous section using Gaussian random noise with mean $(0, 0, 28)$ and standard deviation $10$ as the initial guess, rather than a time stepping solution from a coarse grid.

\begin{figure}[h!]
    \center
    \begin{subfigure}[t]{0.48\textwidth}
        \includegraphics[width=0.9\textwidth]{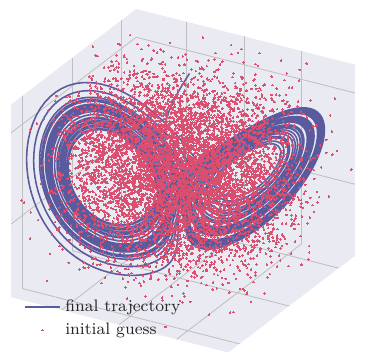}
        \caption{Phase space plot}\label{fig:rand_phasespace}
    \end{subfigure}
    \begin{subfigure}[t]{0.48\textwidth}
        \includegraphics[width=0.9\textwidth]{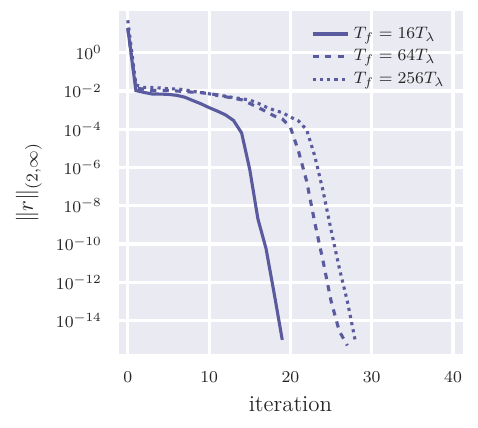}
        \caption{Residual convergence}\label{fig:rand_residual}
    \end{subfigure}
    \caption{Multigrid convergence from a initial trajectory generated from Gaussian noise. Subfigure (a) shows the trajectory found using the proposed LSR MGinT algorithm. Subfigure (b) presents residual convergence history of F-cycle multigrid with LSR for three Lorenz trajectories of different lengths. Solid: $16 T_\lambda$, $n_t = 2^{14}$; dash: $64 T_\lambda$, $n_t = 2^{16}$; dot: $256 T_\lambda$, $n_t = 2^{18}$. The iteration count grows slowly with trajectory length, while the random initial guess leads to increased parallelism relative to the coarse IVP initial guess.}
    \label{fig:rand_convergence}
\end{figure}

These results are presented in Figure~\ref{fig:rand_convergence}. Note that the convergence is not as fast or robust as with the coarse initialization. However, since the initialization does not require sequential time stepping and the iteration count grows slowly (e.g. sub-linearly) as the simulation length increases, this method approaches the optimal \BigO{\log(n_t)} complexity.

\subsubsection{Data Assimilation Task}

\begin{figure}[h!]
    \center
    \includegraphics[width=0.9\textwidth]{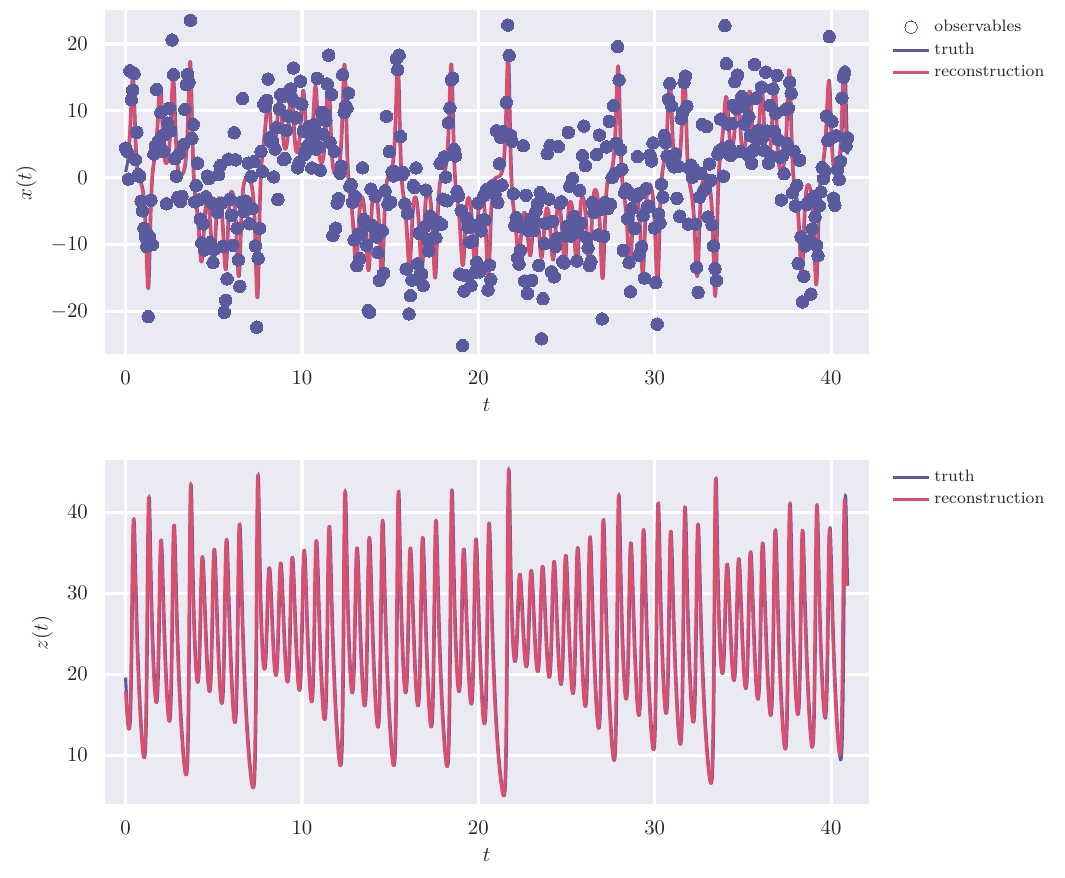}
    \caption{
        Data assimilation for Lorenz based on limited noising sampling of the $x$ coordinate.
        The top panel plots the $x$ coordinate over time, for which observable data (blue circles) was made available, while the bottom panel plots the $z$ coordinate, for which there was no data.
        Both panels plot the reconstructed trajectory on top of the trajectory used to generate the data.
        A weighted norm is used in LSR to prioritize observed data. 
        Note after $14$ MGinT iterations the reconstruction matches the truth.}
    \label{fig:data_assim}
\end{figure}

Because LSR approximately solves the LSS problem, we hypothesize that it should be able to solve more general inverse problems with little modification.
To illustrate this, we simulate a data assimilation task for the Lorenz system by reconstructing a 3D trajectory from sparse, noisy observations of only the $x$ variable.
The results are convincing, as seen in Figure~\ref{fig:data_assim}.

To produce this result, we generated a trajectory of the Lorenz system with sequential time stepping, (truth), then we generated synthetic observations of this trajectory by taking the $x$-value at every 128th time point and adding to it Gaussian random noise with mean zero and standard deviation one.
Then, we reconstructed the trajectory by initializing the $y$ and $z$ values to zero and applying the full multigrid algorithm, which converged to a residual tolerance of $10^{-8}$ in 16 iterations.
Using the Euclidean norm, LSR treats all the spatial variables in the initial guess the same.
However, for this problem, we have some confidence in our initial guess for the $x$ variable, but no confidence in the initial guess for the $y$ and $z$ variables, so we instead use a weighted norm with weight $1$ for the $y$ and $z$ variables, and weight $5$ for the $x$ variable.
This penalizes updates to the $x$ variable, ensuring that LSR better tracks the observable data.

\section{Conclusion}%
\label{sec:Concl}
In this work, we have shown that the breakdown of parallel-in-time (PinT) methods applied to chaotic systems can be isolated to the PinT relaxation scheme. The standard FCF relaxation alone fails to resolve the problem even in absence of a coarse-grid solve.
This sets this work apart from other PinT literature that tends to focus on correcting the coarse-grid equation.
We have provided evidence, both analytical and empirical, that LSR has timescale independent convergence for a uniformly hyperbolic chaotic system.
We have also seen that LSR is well-suited as a smoother in a multigrid-in-time (MGinT) algorithm for chaotic systems, exhibiting slow or no growth in required iterations to reach a fixed residual tolerance for the three-dimensional Lorenz system.
This provides evidence that a MGinT algorithm for chaotic and turbulent systems is attainable, which would enable the simulation of a chaotic system in \BigO{\log(n_t)} time, rather than the \BigO{n_t} time required for sequential time-stepping.

Further, we leveraged the LSR-MGinT algorithm to solve a data assimilation problem for the Lorenz system with no degredation in convergence and with excellent reconstruction accuracy.
Future work will explore more complex inverse problems, such as online optimization of neural network physics corrections or optimization aided design for chaotic and turbulent systems.

There are, of course, limitations to the current approach.
Most obvious of these is that we have so far not demonstrated LSR-MGinT to work for any system other than the Lorenz system.
For chaotic partial differential equations, the dynamics are often multiscale, with chaotic and non-chaotic modes ranging from very fast, with large positive or negative Lyapunov exponent $\lambda_j$, to very slow, with $\lambda_j$ near zero.
The residual convergence bound approaches 1 as the smallest nonzero $\lambda_j$ approaches zero.
Therefore, we expect that worst-case LSR convergence will be slow for systems having such "near neutral" modes.
However, because these modes evolve on long time scales, they are essentially nonchaotic with respect to the fine-grid dynamics, so it is our belief that they can be adequately resolved using a coarse-grid that targets them directly.
There is already evidence in the literature that for turbulence, a particular combination of fine and coarse grids can produce more accurate statistics than a coarse Reynolds-averaged Navier-Stokes simulation on its own \cite{Thibaut2018PararealTurbulence,Guzik2023MGRITTurbulence}, even without resolving the fine scale turbulence. 
The development of an appropriate coarse grid for chaotic PDEs will be the subject of future work.

Further, although LSR-MGinT can scalably produce a trajectory of the system, the question remains: is it a \emph{good} trajectory?
That is, can shadowing be trusted to provide a trajectory that follows the expected ergodic statistics?
The prevailing wisdom says no \cite{CHANDRAMOORTHY2021110389}, but anecdotally, the trajectories obtained from LSR-MGinT for the Lorenz system tend to better match the ergodic statistics than those obtained from typical Least-Squares Shadowing (LSS).
Future work will attempt to identify when and why LSR-MGinT might converge to a trajectory with more accurate statistics than the least squares shadow.

\section*{Auspices}
Sandia National Laboratories is a multimission laboratory managed and operated by National Technology \& Engineering Solutions of Sandia, LLC, a wholly owned subsidiary of Honeywell International Inc., for the U.S. Department of Energy’s National Nuclear Security Administration under contract DE-NA0003525.
This work was performed under the auspices of the U.S. Department of Energy by Lawrence Livermore National Laboratory under Contract DE-AC52-07NA27344. LLNL-JRNL-2024640.
This paper describes objective technical results and analysis. Any subjective views or opinions that might be expressed in the paper do not necessarily represent the views of the U.S. Department of Energy or the United States Government.

\pagebreak

\bibliographystyle{unsrt}%
\bibliography{refs_cleaned}

\appendix
\section{Additional Algorithms}%
\label{apx:Algs}

\begin{algorithm}
    \caption{$\LS(\vu, \eta, \tau, \alpha, \omega)$: Linearized local shadowing update with MGRIT $\tau$-correction and overrelaxation}%
    \label{alg:lsr_lin}
    \begin{algorithmic}
        \State Solve: \begin{equation}\label{eqn:lsr_update_lin}
            \vp, \; \deta = \argmin_{\vp, \deta} \frac{1}{2} \| \vp \|^2 + \frac{1}{2} \left\| \pderiv{\Phi^m}{\vu_{0}}\vp + \pderiv{\Phi^m}{\eta} \deta - \vr \right\|^2 + \frac{\alpha^2 \deta^2}{2},
        \end{equation}
        where $\vr = \vv_m - \vu_m$, $\vv_i = \Phi(\vv_{i-1}, (1 + \eta_i)h) + \tau_i$ for $i = 1:m$, and $\vv_0 = \vu_0$.
        \State Update: $\vu_0 \gets \vu_0 + \omega\vp$, $\eta_i \gets \eta_i + \deta$ for $i = 1:m$
        \State FC-relax: $\vu_i \gets \Phi(\vu_{i-1}, (1 + \eta_i)h) + \tau_i \text{ for } i = 1:m$
    \end{algorithmic}
\end{algorithm}

\begin{algorithm}
    \caption{$\mathrm{(F,V)}(\vu, \eta, \tau, \alpha, \omega)$, recursive (V, F)-cycle}
    \label{alg:vcycle}
    \begin{algorithmic}
        \For{$k = 1, 2, \dots, \mathrm{nrelax}$} \Comment{Pre-relaxation}
            \State $\mathrm{LSR}(\vu, \eta, \tau, \alpha, \omega)$
        \EndFor
    \If{Not coarsest grid}
        \For{$j = 0, 1, \dots, n_t/m$} \Comment{Restriction}
            \State $\vu^c_j \gets \vu_{mj}$
        \EndFor
        \For{$j = 1, \dots, n_t/m$}
            \State $\eta^c_j \gets \frac{1}{m}\sum_{k=1}^{m} \eta_{m(j-1)+k}$
            \State $\tau^c_j \gets \tau_{m(j-1)+1} + \Phi(\vu_{mj-1}, (1+\eta_{m(j-1)+1})h) - \Phi_c(\vu^c_{j-1}, (1+\eta^c_j)h)$
        \EndFor
        \State $(\vu^c, \eta^c) \gets \mathrm{(F,V)}(\vu^c, \eta^c, \tau^c, \alpha, \omega)$ \Comment{Recursive coarse-grid solve}
        \For{$j = 0, 1, \dots, n_t/m$} \Comment{Prolongation}
            \State $\vu_{mj} \gets \vu^c_j$
        \EndFor
        \For{$j = 1, \dots, n_t/m$}
            \State $\eta_{m(j-1)+1:mj} \gets \eta_{m(j-1)+1:mj} + \eta^c_{j} - \frac{1}{m} \sum_{k=1}^{m} \eta_{m(j-1)+k}$
            \For{$k = 1, 2, \dots, m-1$} %
                \State $\vu_{mj + k} \gets \Phi(\vu_{mj+k-1}, \eta_{mj+k}) + \tau_{mj+k}$
            \EndFor
        \EndFor
    \EndIf
    
    \If{F-cycle} \Comment{Post-relaxation}
        \State $\mathrm{V}(\vu, \eta, \tau, \alpha, \omega)$
    \Else
        \For{$k = 1, 2, \dots, \mathrm{nrelax}$}  
            \State $\mathrm{LSR}(\vu, \eta, \tau, \alpha, \omega)$
        \EndFor
    \EndIf
    \end{algorithmic}
\end{algorithm}

\end{document}